\documentclass[11pt,a4paper]{article}
\usepackage{amsmath,amssymb,amsthm}
\usepackage[margin=25mm]{geometry}
\usepackage[T1,OT1]{fontenc}
\DeclareTextCommandDefault{\k}[1]{{\fontencoding{T1}\fontfamily{lmr}\selectfont\k{#1}}}
\usepackage[linktocpage=true]{hyperref}
\usepackage{cleveref}   
\usepackage{booktabs,array,graphicx,tikz}
\usetikzlibrary{calc}
\usepackage{enumitem}
\usepackage{time}

\theoremstyle{plain}
\newtheorem{thm}{Theorem}[section]
\newtheorem{prop}[thm]{Proposition}
\newtheorem{lem}[thm]{Lemma}
\newtheorem{cor}[thm]{Corollary}
\newtheorem{conj}[thm]{Conjecture}
\theoremstyle{definition}

\newtheorem{rem}[thm]{Remark}
\newtheorem{eg}[thm]{Example}
\newtheorem{q}[thm]{Question}
\theoremstyle{plain}
\newtheorem{thmA}{Theorem}

\numberwithin{equation}{section}

\def\tw{0.25}\def\th{0.5}
\tikzset{kn/.style={line width=0.9pt,line cap=round},
         kw/.style={white,line width=4.2pt,shorten <=1.6pt,shorten >=1.6pt},
         hl/.style={fill=black!11,draw=none,rounded corners=5pt}}
\newcommand{\vhalf}[3]{%
  \ifnum#3>0
    \draw[kn] ({#1-\tw},{#2}) .. controls ({#1-\tw},{#2+0.5*\th}) and ({#1+\tw},{#2+0.5*\th}) .. ({#1+\tw},{#2+\th});
    \draw[kw] ({#1-\tw},{#2+\th}) .. controls ({#1-\tw},{#2+0.5*\th}) and ({#1+\tw},{#2+0.5*\th}) .. ({#1+\tw},{#2});
    \draw[kn] ({#1-\tw},{#2+\th}) .. controls ({#1-\tw},{#2+0.5*\th}) and ({#1+\tw},{#2+0.5*\th}) .. ({#1+\tw},{#2});
  \else
    \draw[kn] ({#1-\tw},{#2+\th}) .. controls ({#1-\tw},{#2+0.5*\th}) and ({#1+\tw},{#2+0.5*\th}) .. ({#1+\tw},{#2});
    \draw[kw] ({#1-\tw},{#2}) .. controls ({#1-\tw},{#2+0.5*\th}) and ({#1+\tw},{#2+0.5*\th}) .. ({#1+\tw},{#2+\th});
    \draw[kn] ({#1-\tw},{#2}) .. controls ({#1-\tw},{#2+0.5*\th}) and ({#1+\tw},{#2+0.5*\th}) .. ({#1+\tw},{#2+\th});
  \fi}
\newcommand{\hhalf}[3]{%
  \ifnum#3>0
    \draw[kn] ({#1},{#2-\tw}) .. controls ({#1+0.5*\th},{#2-\tw}) and ({#1+0.5*\th},{#2+\tw}) .. ({#1+\th},{#2+\tw});
    \draw[kw] ({#1},{#2+\tw}) .. controls ({#1+0.5*\th},{#2+\tw}) and ({#1+0.5*\th},{#2-\tw}) .. ({#1+\th},{#2-\tw});
    \draw[kn] ({#1},{#2+\tw}) .. controls ({#1+0.5*\th},{#2+\tw}) and ({#1+0.5*\th},{#2-\tw}) .. ({#1+\th},{#2-\tw});
  \else
    \draw[kn] ({#1},{#2+\tw}) .. controls ({#1+0.5*\th},{#2+\tw}) and ({#1+0.5*\th},{#2-\tw}) .. ({#1+\th},{#2-\tw});
    \draw[kw] ({#1},{#2-\tw}) .. controls ({#1+0.5*\th},{#2-\tw}) and ({#1+0.5*\th},{#2+\tw}) .. ({#1+\th},{#2+\tw});
    \draw[kn] ({#1},{#2-\tw}) .. controls ({#1+0.5*\th},{#2-\tw}) and ({#1+0.5*\th},{#2+\tw}) .. ({#1+\th},{#2+\tw});
  \fi}
\newcommand{\vtwist}[4]{\ifnum#3>0 \foreach \k in {1,...,#3} {\vhalf{#1}{#2+(\k-1)*\th}{#4}}\fi}
\newcommand{\vzero}[3]{\draw[kn] ({#1-\tw},{#2}) -- ({#1-\tw},{#2+#3}); \draw[kn] ({#1+\tw},{#2}) -- ({#1+\tw},{#2+#3});}
\newcommand{\claspknot}[2]{%
  \fill[hl] (-0.47,-0.12) rectangle (0.47,{#1*\th+0.12});
  \vtwist{0}{0}{#1}{#2}
  \pgfmathsetmacro{\yt}{#1*\th}
  \hhalf{-0.5}{\yt+1.05}{1}\hhalf{0}{\yt+1.05}{1}
  \draw[kn] (-0.25,\yt) .. controls (-0.25,\yt+0.3) and (-0.85,\yt+0.2) .. (-0.85,\yt+0.5)
            .. controls (-0.85,\yt+0.72) and (-0.7,\yt+0.8) .. (-0.5,\yt+0.8);
  \draw[kn] (0.25,\yt) .. controls (0.25,\yt+0.3) and (0.85,\yt+0.2) .. (0.85,\yt+0.5)
            .. controls (0.85,\yt+0.72) and (0.7,\yt+0.8) .. (0.5,\yt+0.8);
  \draw[kn] (-0.5,\yt+1.3) .. controls (-1.1,\yt+1.3) and (-1.5,\yt+0.9) .. (-1.5,\yt+0.2)
            .. controls (-1.5,-0.95) and (-0.25,-0.8) .. (-0.25,0);
  \draw[kn] (0.5,\yt+1.3) .. controls (1.1,\yt+1.3) and (1.5,\yt+0.9) .. (1.5,\yt+0.2)
            .. controls (1.5,-0.95) and (0.25,-0.8) .. (0.25,0);}
\newcommand{\toruspic}[2]{%
  \fill[hl] (-0.47,-0.12) rectangle (0.47,{#1*\th+0.12});
  \vtwist{0}{0}{#1}{#2}
  \pgfmathsetmacro{\yt}{#1*\th}
  \pgfmathsetmacro{\ym}{0.5*#1*\th}
  \draw[kn] (-0.25,\yt) .. controls (-0.25,\yt+0.6) and (-1.1,\yt+0.6) .. (-1.1,\ym)
            .. controls (-1.1,-0.6) and (-0.25,-0.6) .. (-0.25,0);
  \draw[kn] (0.25,\yt) .. controls (0.25,\yt+0.6) and (1.1,\yt+0.6) .. (1.1,\ym)
            .. controls (1.1,-0.6) and (0.25,-0.6) .. (0.25,0);}

\newcommand{\atlascell}[4]{%
  \begin{minipage}[t]{0.158\textwidth}\centering\fontsize{7.5}{9}\selectfont
  $E_{#1}$ (#2 cr.)\\[1pt]
  \includegraphics[width=\linewidth,page=#1]{ju_4move_fig_cells.pdf}\\[0.5pt]
  #4\\ #3\strut
  \end{minipage}}

\newcommand{\Z}{\mathbb{Z}}
\newcommand{\F}{\mathbb{F}}
\newcommand{\I}{\sqrt{-1}}
\newcommand{\unknot}{U}
\newcommand{\DSg}{\mathcal{R}_4}   
\newcommand{\cab}[2]{C_{#1,#2}}
\newcommand{\fmove}{\overset{4}{\longleftrightarrow}}

\title{\bfseries Unknotting by 4-moves}
\author{\Large Jun Ueki}
\date{}

\begin{document}
\maketitle

\begin{abstract}
Nakanishi conjectured in 1979 that every knot is unknotted by 4-moves, each of which inserts or removes four half twists between two arcs.
We verify the conjecture for all prime knots with at most 14 crossings, for all 2-cables of the figure-eight knot and of the torus knots $T(2,5)$ and $T(2,7)$, and for six torus knots.
For a 2-cable of the figure-eight knot, we give a sequence of 16 four-moves, none of which raises the number of crossings.
We then restrict the 4-moves to pairs of arcs with opposite directions.
We conjecture that a knot $K$ is unknotted by such moves if and only if its HOMFLYPT polynomial satisfies $P(K;\sqrt{-1},z)=1$, and we verify this for all prime knots with at most 14 crossings.
We also prove that such moves change $K$ into a knot with trivial Alexander polynomial if and only if $\Delta_K(t)\equiv1$ modulo $2$.
\end{abstract}

{\renewcommand{\thefootnote}{}\footnotetext{\textit{Date:} \today \ \ \now \ (GMT=JST$-9$). \\
\textit{2020 Mathematics Subject Classification.} 57K10 (primary); 57K14, 57-08 (secondary).\\
\textit{Keywords.} 4-move, antiparallel 4-move, Nakanishi's conjecture, cable knot, figure-eight knot, HOMFLYPT polynomial, Alexander polynomial.}}

{\small \setcounter{tocdepth}{1}\tableofcontents}

\section{Introduction}\label{sec:intro}

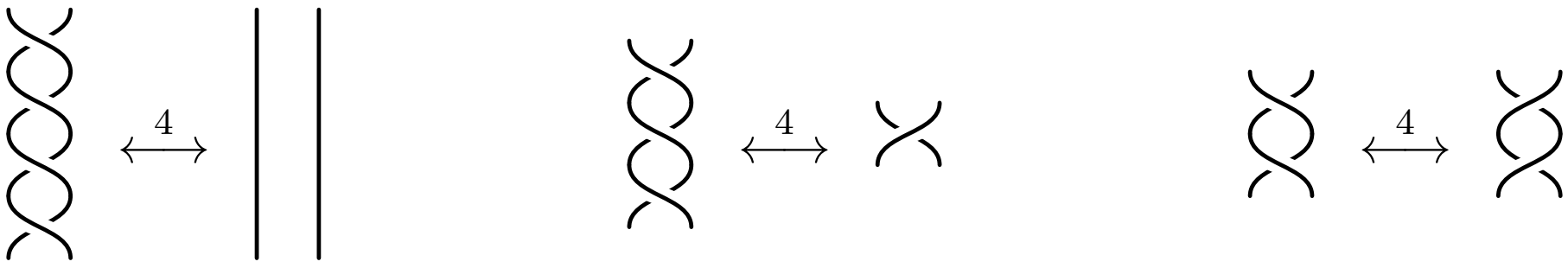
\begin{figure}[ht]
\centering
\begin{tikzpicture}[scale=0.95]
  \begin{scope}[xshift=0cm] \vtwist{0}{0}{4}{1} \node at (1.0,1) {$\fmove$}; \vzero{2.0}{0}{2}\end{scope}
  \begin{scope}[xshift=5.0cm] \vtwist{0}{0.25}{3}{1} \node at (1.0,1) {$\fmove$}; \vtwist{2.0}{0.75}{1}{-1}\end{scope}
  \begin{scope}[xshift=10.0cm] \vtwist{0}{0.5}{2}{1} \node at (1.0,1) {$\fmove$}; \vtwist{2.0}{0.5}{2}{-1}\end{scope}
\end{tikzpicture}
\caption{A 4-move in three equivalent forms: $k$ half twists are replaced by $k-4$ half twists, for $k=4,3,2$. The mirror images of these pictures are also 4-moves.}
\label{fig:4move}
\end{figure}

A \emph{4-move} on a knot $K$ is the following change of a diagram of $K$: two arcs that run side by side are replaced by four half twists, or four half twists are replaced by two such arcs (\Cref{fig:4move}, left).
The new diagram is a diagram of a knot $K'$, and we say that the 4-move changes $K$ into $K'$.
A knot is \emph{4-move trivial} if it is changed into the unknot by a finite sequence of 4-moves.

\begin{conj}[Nakanishi, 1979; see {\cite[Conjecture~A]{Nakanishi84}, \cite[Conjecture~A]{NakanishiSuzuki}, \cite[Problem~1.59(3)]{Kirby}, \cite{Przytycki16}}]\label{conj:nakanishi}
Every knot is 4-move trivial.
\end{conj}

The conjecture is known for all knots with at most 12 crossings \cite{DJKS}.
Askitas showed in 1999 that the 2-cable of the trefoil is 4-move trivial, and he proposed the 2-cables of the figure-eight knot as the most likely simplest counterexamples \cite{Askitas99}.
Here a \emph{2-cable} of a knot is a $(2,q)$-cable for an odd integer $q$.

\begin{thmA}\label{thm:main}
The following knots are 4-move trivial.\nopagebreak
\begin{enumerate}[label=\textup{(\arabic*)},leftmargin=*,nosep]
\item\label{item:tables} All prime knots with at most 14 crossings, and hence all connected sums of such knots.
\item\label{item:fig8} All 2-cables of the figure-eight knot $4_1$.
\item\label{item:T25} All 2-cables of the torus knots $T(2,5)$ and $T(2,7)$.
\item\label{item:torus} The torus knots $T(4,5)$, $T(4,7)$, $T(4,9)$, $T(4,11)$, $T(5,6)$, and $T(5,7)$.
\end{enumerate}
\end{thmA}

All sequences of moves are recorded, and a short program checks them (\Cref{subsec:reidemeister}).
The statement \ref{item:fig8} was also proved by Ali \cite{Ali26}, independently of our work (\Cref{subsec:search}); his sequence for the $(2,1)$-cable has 19 four-moves, and the sequence of \Cref{sec:sequence} has 16.

If we orient the knot, then the two arcs of a 4-move have the same direction or opposite directions, and we call the 4-move \emph{parallel} or \emph{antiparallel} accordingly.
This does not depend on the choice of the orientation.
A knot is \emph{antiparallel 4-move trivial} if it is changed into the unknot by a finite sequence of antiparallel 4-moves.
Let $P(K;t,z)$ denote the HOMFLYPT polynomial of a knot $K$, with the skein relation $t^{-1}P(L_+)-tP(L_-)=zP(L_0)$.
It is known that $P(K;\I,z)$ is not changed by antiparallel 4-moves \cite[Corollary~1.8]{Przytycki88}, \cite[Proposition~2(iii)]{ABFR}, \cite[Lemma~3.5]{KT}, so every antiparallel 4-move trivial knot $K$ satisfies
\begin{equation}\label{eq:star}
P(K;\I,z)=1 .
\end{equation}

\begin{thmA}\label{thm:anti}
Let $K$ be a prime knot with at most 14 crossings, or a connected sum of such knots.
Then $K$ is antiparallel 4-move trivial if and only if $P(K;\I,z)=1$.
\end{thmA}

The condition \eqref{eq:star} implies that the Alexander polynomial $\Delta_K(t)$ is congruent to $1$ modulo $2$, but not conversely: the Conway knot has trivial Alexander polynomial, and it does not satisfy \eqref{eq:star}.
On the level of the Alexander polynomial, there is no obstruction other than this congruence.
We state this for a slightly more general move.
For a positive integer $n$, an \emph{antiparallel $2n$-move} on a knot inserts or removes, in a diagram of the knot, $2n$ half twists of the same handedness between two arcs with opposite directions.
Thus an antiparallel 4-move is the case $n=2$.

\begin{thmA}\label{thm:alexander}
Let $p$ be a prime number and let $K$ be a knot.
Then $\Delta_K(t)\equiv1$ modulo $p$ if and only if $K$ is changed into a knot with trivial Alexander polynomial by a finite sequence of antiparallel $2p$-moves.
\end{thmA}

The ``if'' part of \Cref{thm:alexander} goes back to Fox \cite{Fox58}; our contribution is the ``only if'' part.
For $p=2$, the moves of \Cref{thm:alexander} are the antiparallel 4-moves.
Askitas recently showed that every knot is changed into a knot with trivial Alexander polynomial by 4-moves \cite{Askitas26}.
By \Cref{thm:alexander}, antiparallel 4-moves suffice for this if and only if $\Delta_K(t)\equiv1$ modulo $2$; for all other knots, parallel 4-moves are needed.

\begin{conj}\label{conj:anti}
A knot $K$ is antiparallel 4-move trivial if and only if $P(K;\I,z)=1$.
\end{conj}

By the case $p=2$ of \Cref{thm:alexander}, it is enough to prove \Cref{conj:anti} for knots with trivial Alexander polynomial (\Cref{subsec:conjecture}).

This article is organized as follows.
In \Cref{sec:background}, we recall the 4-move and the known results.
In \Cref{sec:sequence}, we give the sequence of 16 four-moves for a 2-cable of $4_1$, we describe the recorded moves and the program that checks them, and we explain how the sequence was found.
In \Cref{sec:further}, we prove the other parts of \Cref{thm:main}.
In \Cref{sec:anti}, we study antiparallel moves, and we prove \Cref{thm:anti} and \Cref{thm:alexander}.
In \Cref{sec:five-two}, we report on the 2-cables of $5_2$, which our searches did not unknot, and we ask why they seem to be harder than those of $4_1$.
In \Cref{sec:files}, we describe the programs and the data.

\section{Background}\label{sec:background}

\subsection{The 4-move}\label{subsec:fourmove}
In the definition of a 4-move, the two arcs are the intersection of the diagram with a disk in the plane that contains no crossing, and the move does not use an orientation of the knot.
Two half twists of opposite handedness cancel by a Reidemeister~II move.
Hence, for every integer $k$, a 4-move changes a twist region with $k$ half twists into a twist region with $k-4$ half twists, where a negative number means half twists of the opposite handedness.
\Cref{fig:4move} also shows the cases $k=3$ and $k=2$; in the case $k=2$, the move reverses both crossings of a clasp.
Two knots are \emph{4-move equivalent} if one is changed into the other by a finite sequence of 4-moves.

\begin{figure}[ht]
\centering
\begin{tikzpicture}[scale=0.95]
  \begin{scope}[xshift=0cm]\claspknot{2}{1}\node at (0,-1.05) {$4_1$};\end{scope}
  \node at (2.15,0.9) {$\fmove$};
  \begin{scope}[xshift=4.3cm]\claspknot{2}{-1}\end{scope}
  \node at (6.35,0.9) {$\sim$};
  \begin{scope}[xshift=8.0cm,yshift=0.15cm]\toruspic{3}{1}\node at (0,-1.2) {$3_1$};\end{scope}
  \node at (9.75,0.9) {$\fmove$};
  \begin{scope}[xshift=11.5cm,yshift=0.65cm]\toruspic{1}{-1}\node at (0,-1.7) {$\unknot$};\end{scope}
\end{tikzpicture}
\caption{Two 4-moves change the figure-eight knot into the unknot. Each move is applied in the shaded region; the symbol $\sim$ denotes an isotopy.}
\label{fig:examples}
\end{figure}
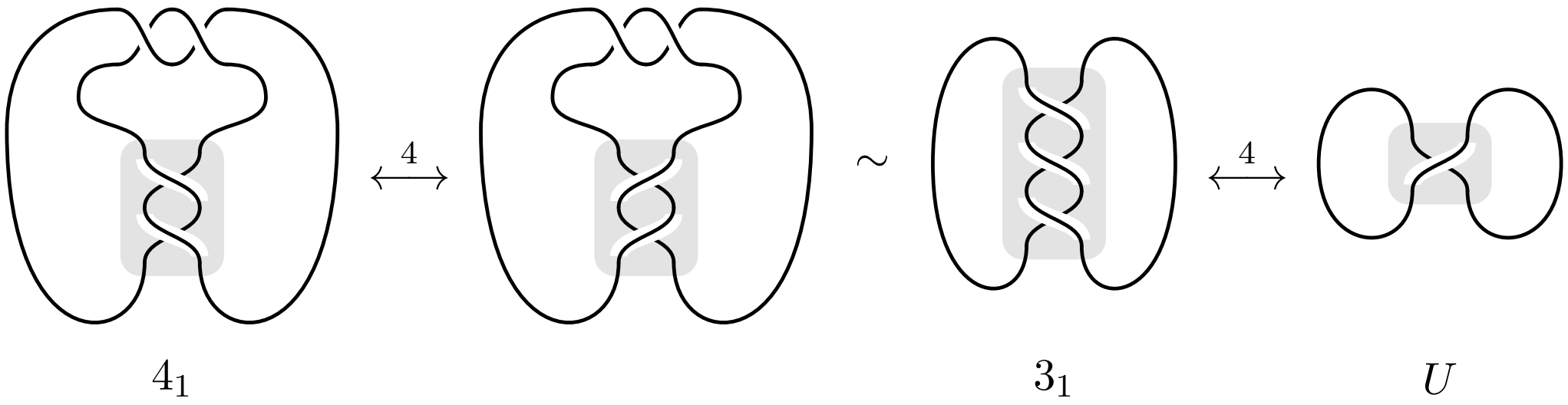

The first two knots of the table show how the move works (\Cref{fig:examples}; see also \cite[Fig.~1]{KT}).
The trefoil $3_1$ is the closure of a twist region with three half twists, and the 4-move with $k=3$ changes it into a diagram of the unknot $\unknot$ with one crossing.
The figure-eight knot $4_1$ has a diagram that consists of two twist regions with two half twists each.
If we reverse one of them by the 4-move with $k=2$, then we obtain a diagram of the trefoil.
Hence two 4-moves change $4_1$ into the unknot.
Kanenobu and Takioka \cite{KT} define the \emph{4-move unknotting number} $u_4(K)$ of a knot $K$ as the least number of 4-moves that change $K$ into the unknot; in these terms, $u_4(3_1)=1$ and $u_4(4_1)=2$ \cite{KT}.

The analogous moves with fewer half twists are well understood.
A 2-move is a crossing change, so every knot is changed into the unknot by 2-moves.
The corresponding conjecture for 3-moves, due to Montesinos and Nakanishi, concerns links, and it was disproved by D\k{a}bkowski and Przytycki \cite{DP3move}.

\subsection{Known results}\label{subsec:history}
Besides the knots with at most 12 crossings, \Cref{conj:nakanishi} is known for 2-algebraic knots (the algebraic knots in the sense of Conway) and for knots that are closures of 3-braids \cite[\S3]{Przytycki16}.
Askitas also gave a version of his reduction for tangles, which shows that every 2-cable of a connected sum of trefoils is 4-move trivial \cite[Corollary~1.2]{Askitas99b}.
For links, the analogous question of Kawauchi, whether two link-homotopic links are always 4-move equivalent, was answered in the negative by D\k{a}bkowski and Przytycki \cite{DabkowskiPrzytycki}.
No obstruction is known for knots.
Let $K$ be a knot in $S^3$.
D\k{a}bkowski and Sahi introduced a certain quotient $\DSg(K)$ of the group $\pi_1(S^3-K)$ and proved that it is an invariant of 4-move equivalence \cite[Proposition~2.3]{DS}.
For the unknot $\unknot$, we have $\DSg(\unknot)\cong\Z$.
Brittenham, Hermiller, and Todd proved that $\DSg(K)\cong\Z$ if $K$ has bridge number $3$ \cite[Theorem~4.8]{BHT}.
By computer, they also proved that $\DSg(K)\cong\Z$ if $K$ is alternating and has at most 20 crossings, with some possible exceptions that have 15 to 20 crossings \cite[Theorem~5.1]{BHT}.
They asked whether $\DSg(K)\cong\Z$ for every $K$ \cite[Question~6.1]{BHT}.
Guerville-Ball\'e and Viu-Sos attempted to give an affirmative answer \cite{GuervilleViuSos}, but the answer is not known.

Twists between two strands with opposite directions are a special case of the congruence of knots in the sense of Fox \cite{Fox58,NakanishiSuzuki}, and Przytycki studied them systematically under the name of $\bar t_{2n}$-moves \cite{Przytycki88}; in this notation, a parallel 4-move is a $t_4$-move, and an antiparallel $2n$-move is a $\bar t_{2n}$-move.
It is known that $5_2$ is antiparallel 4-move trivial \cite[Example~3.3]{Przytycki88}, that among the twist knots $4_1,6_1,8_1,\dots$, exactly those with an even number of full twists are antiparallel 4-move trivial \cite[Proposition~4]{ABFR}, and that no nontrivial fibered knot is antiparallel 4-move trivial \cite[Theorem~1]{ABFR}.

For the Alexander polynomial, the following is known.
It goes back to Fox \cite{Fox58} that an antiparallel $2n$-move does not change the Alexander polynomial modulo $n$, and two knots that differ by such a move have Seifert matrices that are congruent modulo $n$ \cite[Theorem~3.2]{Przytycki88}.
For $n=1$, an antiparallel 2-move is a crossing change, so the question which knots are unknotted is of interest only for $n\ge2$.
Knots that are changed into a knot with trivial Alexander polynomial by one antiparallel $2n$-move are studied in \cite{Borodzik}.
McCoy \cite{McCoy} studies more general twists, on any number of strands with total linking number zero, and shows that one such twist changes the algebraic genus of a knot by at most $1$; this invariant is $0$ exactly for the knots with trivial Alexander polynomial.
For 4-moves without a condition on the directions, Askitas showed that every knot is changed into a knot with trivial Alexander polynomial \cite{Askitas26}.
\Cref{thm:alexander} determines, for every prime number $p$, the knots that are changed into a knot with trivial Alexander polynomial by antiparallel $2p$-moves.

\section{The 2-cables of the figure-eight knot}\label{sec:sequence}

\subsection{The cable}\label{subsec:cables}
Let $K$ be a knot and let $q$ be an odd integer.
Let $\mu$ be a meridian and let $\lambda$ be a preferred longitude on the boundary of a tubular neighborhood of $K$.
The \emph{$(2,q)$-cable} $\cab{2}{q}(K)$ of $K$ is the simple closed curve on this boundary in the homology class $2\lambda+q\mu$.
Concretely, let $D$ be a diagram of $K$ with $c$ crossings and writhe $w$.
Draw a second copy of $D$ alongside $D$, and insert $q-2w$ half twists between the two copies.
The result is a diagram of $\cab{2}{q}(K)$ with $4c+|q-2w|$ crossings; we call it a \emph{double} of $D$.
Here the two strands of the cable are oriented in the same direction, and a positive number of half twists means half twists with positive crossings.

\begin{lem}\label{lem:allq}
If the knot $\cab{2}{-1}(4_1)$ is 4-move trivial, then every 2-cable of $4_1$ is 4-move trivial.
\end{lem}

\begin{proof}
The mirror image of a 4-move is a 4-move, so if a knot is 4-move trivial, then so is its mirror image.
Since $4_1$ is amphichiral, the mirror image of $\cab{2}{-1}(4_1)$ is $\cab{2}{1}(4_1)$.
A 4-move between the two strands of a $(2,q)$-cable changes it into the $(2,q+4)$-cable or into the $(2,q-4)$-cable.
Since every odd integer is congruent to $1$ or $-1$ modulo $4$, the claim follows.
\end{proof}

\begin{figure}[ht]
\centering
\includegraphics[width=0.96\textwidth]{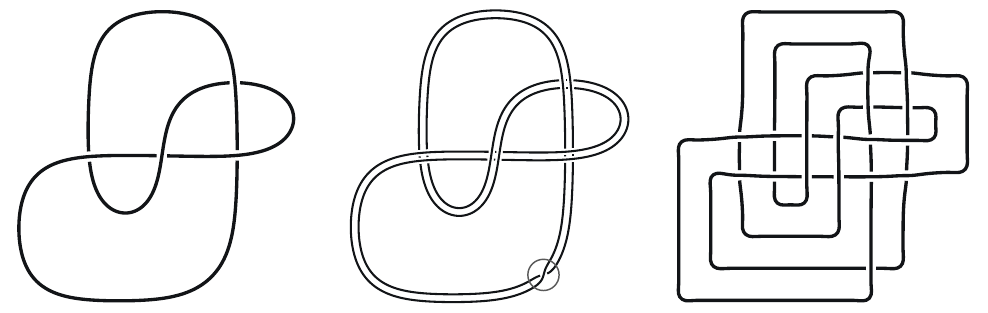}
\caption{The starting diagram.
Left: a 4-crossing diagram of the figure-eight knot $4_1$.
Middle: its double with one half twist (in the circle), a diagram of $\cab{2}{-1}(4_1)$ with 17 crossings.
Right: the starting diagram $D_1$. It is the middle diagram after an isotopy of the plane that moves the two strands apart.
At each crossing, the under strand is drawn with a gap.}
\label{fig:d1}
\end{figure}

A 4-crossing diagram of $4_1$ has writhe $0$.
Hence the double of such a diagram with one half twist with a negative crossing is a diagram of $\cab{2}{-1}(4_1)$ with $4\cdot 4+1=17$ crossings.
The number 17 is the crossing number of this knot: every satellite knot with at most 16 crossings is a satellite of the trefoil \cite[p.~43]{HTW}, whereas the only companion of this cable is $4_1$.
The sequence of moves starts at the diagram $D_1$ on the right of \Cref{fig:d1}, which is a double of this kind.
\Cref{subsec:reidemeister} contains a second description of this knot, as the closure of a braid, which is used in the verification.

\subsection{Arc moves}\label{subsec:arcs}
Between the 4-moves, we change a diagram by moves of the following kind.
An \emph{over-arc} of a diagram is an arc of the diagram without self-crossings that begins and ends at points that are not crossings and that is the over strand at each crossing through which it passes.
An \emph{under-arc} is defined in the same way with ``under'' in the place of ``over''.
An \emph{arc move} replaces an over-arc by another over-arc with the same endpoints, or an under-arc by another under-arc with the same endpoints, and does not change the rest of the diagram.

An arc move does not change the knot.
Indeed, we can lift an over-arc above the rest of the knot, move it there to the lift of the new over-arc, and put it down.
Hence an arc move is a composition of Reidemeister moves.
For example, a Reidemeister~III move is an arc move in which an over-arc with two crossings is replaced by another over-arc with two crossings.
An arc move is easy to see in a picture, since only one arc moves and it stays above or below everything else; this is why we state the sequence in terms of arc moves.

\subsection{The sequence}\label{subsec:sequence}
\begin{figure}[ht]
\centering
\includegraphics[width=\textwidth]{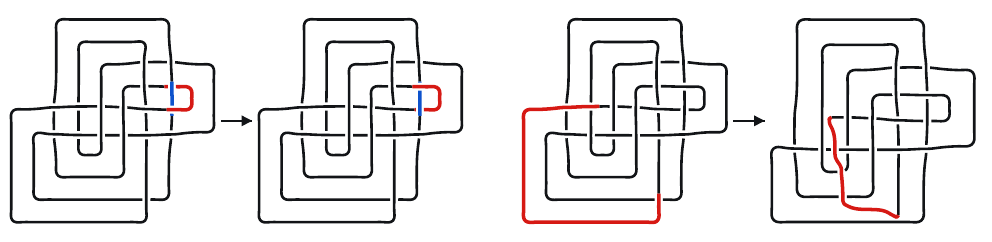}
\caption{Left: the first 4-move, from $D_1=E_1$ to $D_2$; the two crossings between the red strand and the blue strand are reversed.
Right: the first arc move after $D_1$; it is applied to the diagram $D_3$, and the over-arc in red moves.}
\label{fig:move1}
\end{figure}

The left half of \Cref{fig:move1} shows the first 4-move of the sequence.
In the diagram $D_1$, the red strand and the blue strand form a twist region with two half twists.
This is the case $k=2$ of \Cref{fig:4move}: the move reverses the two crossings of the twist region and does not change the rest of the diagram.
The right half shows the first arc move, in which an over-arc with three crossings is replaced by another over-arc with three crossings.

\begin{figure}[t]
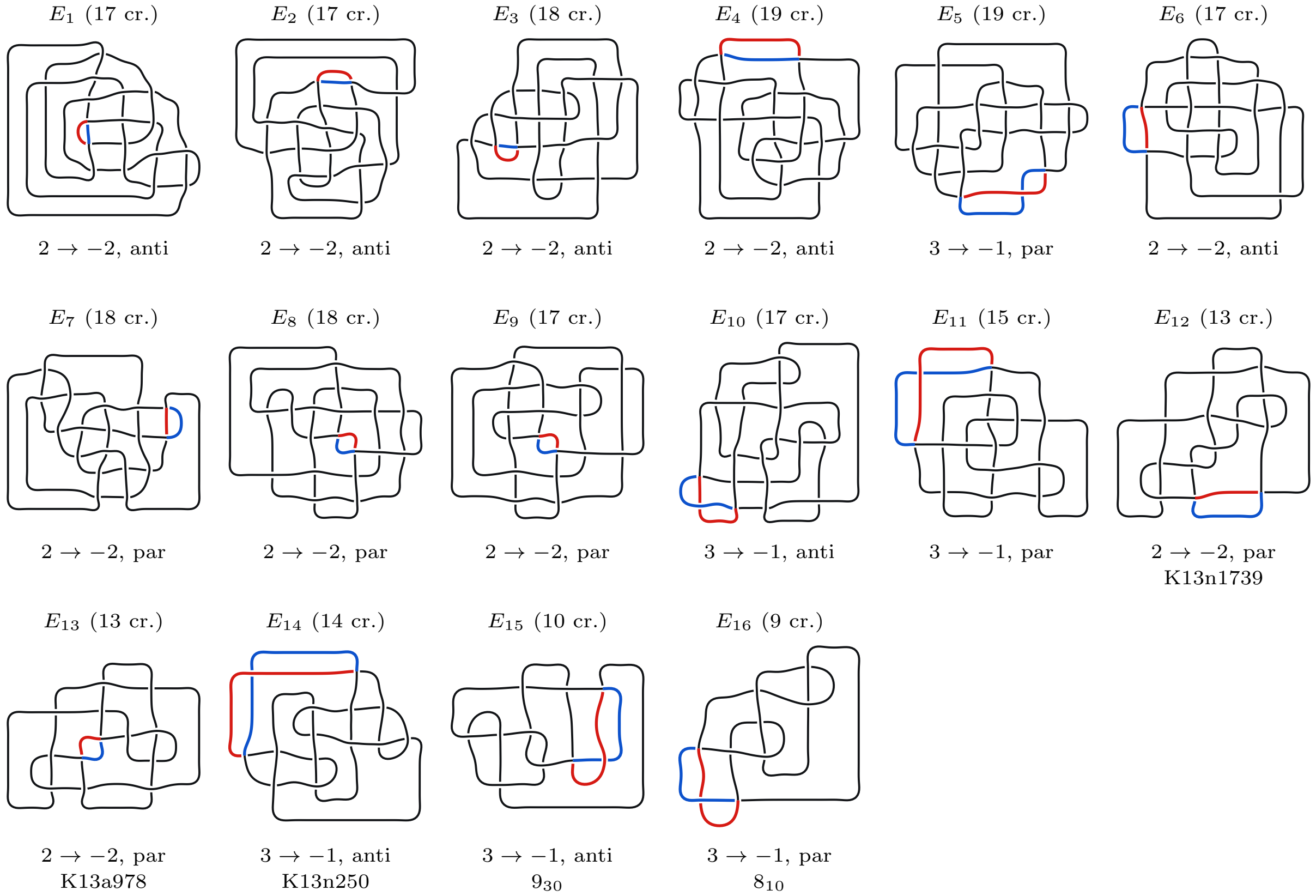

\centering
\atlascell{1}{17}{}{$2\to-2$, anti}\hfill\atlascell{2}{17}{}{$2\to-2$, anti}\hfill\atlascell{3}{18}{}{$2\to-2$, anti}\hfill\atlascell{4}{19}{}{$2\to-2$, anti}\hfill\atlascell{5}{19}{}{$3\to-1$, par}\hfill\atlascell{6}{17}{}{$2\to-2$, anti}%
\par\vspace{6pt}
\atlascell{7}{18}{}{$2\to-2$, par}\hfill\atlascell{8}{18}{}{$2\to-2$, par}\hfill\atlascell{9}{17}{}{$2\to-2$, par}\hfill\atlascell{10}{17}{}{$3\to-1$, anti}\hfill\atlascell{11}{15}{}{$3\to-1$, par}\hfill\atlascell{12}{13}{K13n1739}{$2\to-2$, par}%
\par\vspace{6pt}
\atlascell{13}{13}{K13a978}{$2\to-2$, par}\hfill\atlascell{14}{14}{K13n250}{$3\to-1$, anti}\hfill\atlascell{15}{10}{$9_{30}$}{$3\to-1$, anti}\hfill\atlascell{16}{9}{$8_{10}$}{$3\to-1$, par}\hfill\makebox[0.158\textwidth]{}\hfill\makebox[0.158\textwidth]{}%
\caption{The diagrams $E_1,\dots,E_{16}$ of the sequence, with their numbers of crossings.
In each picture, the red strand and the blue strand form the twist region to which the $i$-th 4-move is applied, and $k\to k-4$ below the picture gives the numbers of half twists before and after the move.
The words ``anti'' and ``par'' mean that the move is antiparallel and parallel, respectively.
The names below some pictures are the names of the knots, as identified by SnapPy \cite{SnapPy}; the proof does not use them.}
\label{fig:atlas}
\end{figure}

The sequence consists of diagrams
\[
D_1,\ E_1,\ D_2,\ E_2,\ \dots,\ D_{16},\ E_{16},\ D_{17},
\]
where $D_i$ is changed into $E_i$ by arc moves and $E_i$ is changed into $D_{i+1}$ by one 4-move, for each $i\in\{1,\dots,16\}$.
\Cref{fig:atlas} shows the diagrams $E_1,\dots,E_{16}$.
In each diagram $E_i$, the red strand and the blue strand form a twist region with $k_i\in\{2,3\}$ half twists, and the $i$-th 4-move replaces these half twists by $k_i-4$ half twists.

\begin{prop}\label{prop:sequence}
Let $r_1,\dots,r_{16}$ be the numbers $0,0,4,2,3,1,3,2,4,4,2,2,0,3,3,1$.
For each $i\in\{1,\dots,16\}$, the diagram $D_i$ is changed into the diagram $E_i$ by $r_i$ arc moves, and $E_i$ is changed into $D_{i+1}$ by one 4-move.
The diagram $D_{17}$ has seven crossings, and it is changed into the diagram without crossings by three Reidemeister~II moves and one Reidemeister~I move.
All diagrams $D_i$ and $E_i$, and all diagrams between the arc moves, have at most 19 crossings.
\end{prop}

\Cref{prop:sequence} is proved in \Cref{subsec:reidemeister}.
In total, there are 16 four-moves and 34 arc moves.
We have $k_i=2$ for ten values of $i$ and $k_i=3$ for six values.
Hence no 4-move of the sequence raises the number of crossings.

\begin{proof}[Proof of \Cref{thm:main}\ref{item:fig8}]
By \Cref{prop:sequence}, the knot of the diagram $D_1$ is 4-move trivial.
This knot is $\cab{2}{-1}(4_1)$, so the claim follows from \Cref{lem:allq}.
\end{proof}

\subsection{The recorded moves and the checking program}\label{subsec:reidemeister}
A knot diagram with $n$ crossings is stored as a \emph{slot adjacency}.
Each crossing $c\in\{0,\dots,n-1\}$ has four slots $0,1,2,3$ in counterclockwise order, and the strand through the slots $0$ and $2$ is the under strand.
A pair $(c,j)$ of a crossing $c$ and a slot $j\in\{0,1,2,3\}$ is called a \emph{dart}.
An involution on the set of darts records which dart is joined to which by an edge of the diagram.
Two diagrams are \emph{isomorphic} if there is a bijection between their sets of darts that respects the crossings and this involution and that satisfies one of the following two conditions: it respects the cyclic order of the slots and the under strands, or it reverses the cyclic order of the slots and exchanges the under strands and the over strands.
In the first case, the two diagrams differ by an orientation-preserving homeomorphism of the sphere; in the second case, they are the same diagram on the sphere, seen from its two sides, up to such a homeomorphism.
Hence isomorphic diagrams represent the same knot.

For the verification, the starting diagram is described by a braid, with the convention that each generator $\sigma_j$ of a braid group is a positive crossing.
Let $\beta=\sigma_1\sigma_2^{-1}\sigma_1\sigma_2^{-1}\in B_3$, whose closure is $4_1$.
Replacing each generator $\sigma_j^{\pm1}$ by the 4-strand braid $(\sigma_{2j}\sigma_{2j-1}\sigma_{2j+1}\sigma_{2j})^{\pm1}$ gives a braid $\beta^{(2)}\in B_6$, in which every strand of $\beta$ is doubled.
Since $\beta$ has writhe $0$, the closure of $\beta^{(2)}\sigma_1$ is $\cab{2}{1}(4_1)$.
Its mirror image is the closure of the braid
\begin{equation}\label{eq:braid}
\sigma_2^{-1}\sigma_1^{-1}\sigma_3^{-1}\sigma_2^{-1}\,\sigma_4\sigma_5\sigma_3\sigma_4\,\sigma_2^{-1}\sigma_1^{-1}\sigma_3^{-1}\sigma_2^{-1}\,\sigma_4\sigma_5\sigma_3\sigma_4\,\sigma_1^{-1}\in B_6 ,
\end{equation}
and since $4_1$ is amphichiral, this closure is $\cab{2}{-1}(4_1)$.

The sequence is recorded in a file of the repository \cite{UekiCode}.
This file contains the braid word \eqref{eq:braid}, the slot adjacency of the closure of this braid, and a list of moves.
The first move is an arc move that changes this closure into $D_1$; after it, the file contains the moves of \Cref{prop:sequence}.
A 4-move on a twist region with $k$ half twists is recorded as the insertion of four half twists of the opposite handedness between two edges on a common face, followed by $k$ Reidemeister~II moves.
The checking program reads this file, starts from the first diagram, carries out the moves one after another, and performs the following checks.

\begin{enumerate}
\item The first diagram is isomorphic to the closure of the braid \eqref{eq:braid}.
\item After each move, the diagram is a connected planar diagram of a knot.
\item For each insertion of four half twists, the two edges lie on a common face.
\item For each Reidemeister move of type~I or~II, the face that disappears has one edge, or it has two edges and one of them is over at both crossings.
\item For each arc move, the file contains the new diagram, and the two arcs are over at all their crossings, or both are under at all their crossings. If we erase the old arc from the old diagram and the new arc from the new diagram and mark the endpoints of the arcs, then the two results are isomorphic by a bijection that respects the marks.
\item The last diagram has no crossings.
\end{enumerate}
All checks pass.
This proves \Cref{prop:sequence}; by the check~(1), the knot of $D_1$ is $\cab{2}{-1}(4_1)$.
No diagram in the file has more than 23 crossings; the largest ones occur while a 4-move is carried out.

The checking program has about 200 lines, and it uses only the standard library of Python.
It does not use numerical computation, random numbers, or knot theory software, and it does not use the programs with which the moves were found.
The same program checks the sequences of \Cref{sec:further} and \Cref{subsec:proofanti}.

\subsection{Parallel and antiparallel moves in the sequence}\label{subsec:types}
Let $\nabla_K(z)=P(K;1,z)$ denote the Conway polynomial of a knot $K$, and let $a_2(K)$ denote its coefficient of $z^2$.
Let $\Delta_K(t)$ denote the Alexander polynomial, normalized so that $\Delta_K(t^{-1})=\Delta_K(t)$ and $\Delta_K(1)=1$; it is obtained from $\nabla_K(z)$ by $z=t^{1/2}-t^{-1/2}$.

\begin{lem}[Kanenobu--Takioka {\cite[Corollary~3.3 and Proposition~3.4]{KT}}]\label{lem:conway}
Let $K$ and $K'$ be knots that differ by one 4-move, and let $K''$ be the knot with two half twists in the place of the four half twists.
If the move is parallel, then $\nabla_{K}+\nabla_{K'}=(2+z^2)\nabla_{K''}$.
If the move is antiparallel, then $\nabla_{K}+\nabla_{K'}=2\nabla_{K''}$.
\end{lem}

At $t=\I$ we have $z^2=-2$.
Hence \Cref{lem:conway} gives the following rules: a parallel move does not change $|\Delta_K(\I)|$ and changes the parity of $a_2(K)$, whereas an antiparallel move does not change $\nabla_K(z)$ modulo $2$.

\begin{cor}\label{cor:both}
Let $q$ be an odd integer.
Every finite sequence of 4-moves that changes $\cab{2}{q}(4_1)$ into the unknot contains a parallel 4-move and an antiparallel 4-move.
If $q=\pm1$, then it contains at least two parallel 4-moves.
In particular, we have $3\le u_4(\cab{2}{\pm1}(4_1))\le16$.
\end{cor}

\begin{proof}
Let $C=\cab{2}{q}(4_1)$.
We have $\Delta_C(t)=\Delta_{4_1}(t^2)\,\Delta_{T(2,q)}(t)$ with $\Delta_{4_1}(t)=-t+3-t^{-1}$.
Modulo $2$, the first factor is $t^2+1+t^{-2}$, which is not a unit in the ring $\F_2[t,t^{-1}]$.
Hence $\Delta_C(t)\not\equiv1$ modulo $2$, and antiparallel moves alone do not suffice.
Since $|\Delta_{T(2,q)}(\I)|=1$, we have $|\Delta_C(\I)|=|\Delta_{4_1}(-1)|=5$, whereas the unknot has the value $1$.
Hence parallel moves alone do not suffice.
If $q=\pm1$, then $a_2(C)=4a_2(4_1)=-4$ is even, so the number of parallel moves is even.
This gives the lower bound for $u_4$, and the upper bound follows from \Cref{prop:sequence}, since $4_1$ is amphichiral.
\end{proof}

The first half of \Cref{cor:both} answers a question of Mikami Hirasawa, who asked whether the 2-cable of $4_1$ can be unknotted by 4-moves between two strands with opposite directions.
The sequence of \Cref{fig:atlas} consists of eight parallel moves and eight antiparallel moves.

\subsection{How the sequence was found}\label{subsec:search}
The sequence of this article is the last of three sequences, and each of them answered a different question.

\emph{Is the cable 4-move trivial?}
The first sequence was found in October 2026, before \cite{Ali26} appeared, by a beam search on knot diagrams.
All insertions of four half twists were allowed, and each result was simplified by Reidemeister moves.
One feature was essential: two diagrams were put in the same class if their knots have the same values of $|\Delta(\zeta)|$ for nine roots of unity $\zeta$, and only the diagram with the fewest crossings was kept in each class.
Otherwise the search met the same few knots again and again.
The result has 27 four-moves, and 13 of them raise the number of crossings.

\emph{Is it necessary to raise the number of crossings?}
Mikami Hirasawa suggested working mainly with 4-moves in the direction that lowers the number of crossings.
We therefore allowed only 4-moves on twist regions with at least two half twists, together with arc moves that raise the number of crossings by at most $1$.
This makes the number of possible moves of a diagram small, and the search reaches the unknot within seconds.
In December 2026, it gave a sequence of 21 four-moves, none of which raises the number of crossings.

\emph{How few 4-moves are enough?}
After the sequence of 19 four-moves in \cite{Ali26} had appeared, we searched for shorter sequences with the same restricted moves, now from both ends.
From the unknot, we computed an estimate of the number of 4-moves for each knot with at most 14 crossings.
From the cable, we went forward by one 4-move at a time, and we kept the knots with the smallest estimates or with the fewest crossings.
This gave the sequence of \Cref{fig:atlas}.
We do not know whether 16 is the least number.

The three sequences are recorded in the repository \cite{UekiCode} in the same format, and the same program checks all of them (\Cref{tab:three}).
An animation shows the 16 four-moves and the 34 arc moves of the sequence of \Cref{fig:atlas} \cite{UekiVideo}.

\begin{table}[ht]
\centering
\small
\begin{tabular}{l r r r}
\toprule
 & first & second & \Cref{fig:atlas} \\
\midrule
4-moves & 27 & 21 & 16 \\
4-moves that raise the number of crossings & 13 & 0 & 0 \\
parallel 4-moves & 12 & 10 & 8 \\
antiparallel 4-moves & 15 & 11 & 8 \\
largest number of crossings between the moves & 22 & 18 & 19 \\
\bottomrule
\end{tabular}
\medskip
\caption{The three sequences for $\cab{2}{-1}(4_1)$.}
\label{tab:three}
\end{table}

\section{Knots with at most 14 crossings, cables, and torus knots}\label{sec:further}

The programs and the format of the data are not special to the cable of $4_1$.
All sequences of this section are recorded in the repository \cite{UekiCode} in the format of \Cref{subsec:reidemeister}, all of them end at the diagram without crossings, and all of them are checked by the same program.

\begin{proof}[Proof of \Cref{thm:main}\ref{item:tables}]
We use the diagrams of the table of Hoste and Thistlethwaite in SnapPy, which contains one knot of each pair of mirror images.
The table contains 2977 prime knots with at most 12 crossings, 9988 with 13 crossings, and 46972 with 14 crossings; these are the numbers of \cite[Table~A1]{HTW}.
For each of these 59937 knots, the repository contains a sequence of 4-moves, arc moves, and Reidemeister moves of type~I and~II that starts at the diagram of the table and ends at the diagram without crossings.
The checking program confirms all 59937 sequences.
The mirror image of a 4-move is a 4-move, so the first statement follows.
The second statement follows, since a 4-move on a summand of a connected sum is a 4-move on the connected sum.
\end{proof}

The proof relies on the completeness of the table \cite{HTW} and on the diagrams of the table in SnapPy.
The check of the sequences does not use SnapPy, and it takes about three minutes on one processor core.
For the knots with at most 12 crossings, the statement is known \cite{Przytycki16,DJKS}; we include these knots so that the proof does not depend on the earlier results.
The longest recorded sequence has 23 four-moves, and the diagrams between the moves have at most 18 crossings; the sequences are in general not the shortest ones.

\begin{proof}[Proof of \Cref{thm:main}\ref{item:T25} and \ref{item:torus}]
Let $n\in\{5,7\}$.
The diagram of $T(2,n)$ with $n$ crossings has writhe $n$.
Hence its doubles with one half twist have $4n+1$ crossings, and they are diagrams of the knots $\cab{2}{2n+1}(T(2,n))$ and $\cab{2}{2n-1}(T(2,n))$.
As in the proof of \Cref{lem:allq}, every 2-cable of $T(2,n)$ is 4-move equivalent to one of these two knots.
The repository contains a sequence from each of these diagrams to the diagram without crossings (\Cref{tab:others}).
The same holds for the closure of the braid $(\sigma_1\cdots\sigma_{p-1})^q$ for each torus knot $T(p,q)$ of \ref{item:torus}.
\end{proof}

Askitas states in \cite{Askitas99} that, by ideas similar to those for the trefoil, he unknotted the 2-cables of the torus knots $T(2,5)$, $T(2,7)$, $T(2,9)$, and $T(2,11)$; the note does not contain these sequences of moves (see also \cite[p.~89]{Askitas99b} and \cite[footnote~8]{Przytycki16}).
Our sequences give a proof for $T(2,5)$ and $T(2,7)$ that can be checked.
The torus knots $T(3,q)$ are closures of 3-braids, and hence they are 4-move trivial \cite{Przytycki16}.
For the torus knots $T(4,13)$, $T(5,8)$, $T(5,9)$, and $T(6,7)$, the same searches did not succeed; the smallest diagrams that were reached have 15, 16, 18, and 25 crossings, respectively.

\begin{table}[ht]
\centering
\small
\begin{tabular}{l r r r}
\toprule
knot & crossings & 4-moves & largest diagram \\
\midrule
$\cab{2}{9}(T(2,5))$ & 21 & 13 & 23 \\
$\cab{2}{11}(T(2,5))$ & 21 & 12 & 23 \\
$\cab{2}{13}(T(2,7))$ & 29 & 27 & 31 \\
$\cab{2}{15}(T(2,7))$ & 29 & 23 & 29 \\
\midrule
$T(4,5)$ & 15 & 5 & 16 \\
$T(4,7)$ & 21 & 5 & 21 \\
$T(4,9)$ & 27 & 11 & 27 \\
$T(4,11)$ & 33 & 16 & 33 \\
$T(5,6)$ & 24 & 12 & 24 \\
$T(5,7)$ & 28 & 14 & 28 \\
\bottomrule
\end{tabular}
\medskip
\caption{The recorded sequences for \Cref{thm:main}\ref{item:T25} and \ref{item:torus}. The column ``crossings'' gives the number of crossings of the first diagram, which is the closure of a braid, and the last column gives the largest number of crossings of a diagram between the moves.}
\label{tab:others}
\end{table}

\section{Antiparallel 4-moves}\label{sec:anti}

In a twist region between two arcs with opposite directions, a 4-move inserts or removes two full twists.
More generally, for a positive integer $n$, an antiparallel $2n$-move inserts or removes $n$ full twists of the same handedness between two such arcs.

\subsection{The necessary condition}\label{subsec:necessary}
We first recall why \eqref{eq:star} is necessary, and we collect simple properties of the polynomial $P(K;\I,z)$.

\begin{lem}\label{lem:Pi}
Let $K$ be a knot.\nopagebreak
\begin{enumerate}[label=\textup{(\arabic*)},leftmargin=*,nosep]
\item\label{item:inv} The polynomial $P(K;\I,z)$ is not changed by antiparallel 4-moves.
\item\label{item:int} We have $P(K;\I,z)\in\Z[z]$ and $P(K;\I,z)\equiv\nabla_K(z)$ modulo $2$.
\item\label{item:val} We have $P(K;\I,2\I)=1$.
\end{enumerate}
\end{lem}

\begin{proof}
\ref{item:inv} This is known \cite[Corollary~1.8]{Przytycki88}, \cite[Proposition~2(iii)]{ABFR}, \cite[Lemma~3.5]{KT}; we recall the argument.
For each $m\in\Z$, let $K_m$ be the knot with $m$ full twists between two given arcs with opposite directions.
If we smooth one of the crossings of these full twists, then the other crossings of the twist region can be removed by Reidemeister~I moves.
Hence we obtain the same link $L_0$ for all $m$, and the skein relation gives $P(K_{m+1};t,z)=t^{2}P(K_m;t,z)+tzP(L_0;t,z)$, where the full twists with $m>0$ have positive crossings.
At $t=\I$, this is
\[
P(K_{m+1};\I,z)=-P(K_m;\I,z)+\I\,zP(L_0;\I,z),
\]
and it follows that $P(K_{m+2};\I,z)=P(K_m;\I,z)$.

\ref{item:int} For a knot $K$, the polynomial $P(K;t,z)$ has integer coefficients, it contains no negative power of $z$, and it contains only even powers of $t$.
Since $\I^{\,2j}=\pm1\equiv1$ modulo $2$ for each $j\in\Z$, the claim follows from $\nabla_K(z)=P(K;1,z)$.

\ref{item:val} At $t=\I$ and $z=2\I$, the skein relation is $P(L_+)+P(L_-)=-2P(L_0)$.
Let $c(L)$ denote the number of components of a link $L$.
The function $L\mapsto(-1)^{c(L)-1}$ satisfies the same relation, and it takes the value $1$ on the unknot.
Since the skein relation and the value on the unknot determine $P$, we have $P(L;\I,2\I)=(-1)^{c(L)-1}$ for every link $L$.
\end{proof}

By \Cref{lem:Pi}\ref{item:inv}, every antiparallel 4-move trivial knot satisfies \eqref{eq:star}.
By \Cref{lem:Pi}\ref{item:int}, the condition \eqref{eq:star} implies $\Delta_K(t)\equiv1$ modulo $2$.
In particular, the Alexander polynomial of $K$ is not monic of positive degree, so $K$ is not a nontrivial fibered knot; this is the argument of \cite[Theorem~1]{ABFR}.

\begin{lem}\label{lem:sum}
Let $K_1$ and $K_2$ be knots.
Then the connected sum $K_1\# K_2$ satisfies \eqref{eq:star} if and only if both $K_1$ and $K_2$ satisfy \eqref{eq:star}.
\end{lem}

\begin{proof}
We have $P(K_1\#K_2;\I,z)=P(K_1;\I,z)\,P(K_2;\I,z)$ in the ring $\Z[z]$.
If this product is $1$, then the two factors are both $1$ or both $-1$, and \Cref{lem:Pi}\ref{item:val} excludes the second case.
The other direction is clear.
\end{proof}

\subsection{The Alexander polynomial}\label{subsec:alexander}
In this subsection, we prove \Cref{thm:alexander}.
We use the following notation.
Let $F$ be a Seifert surface of $K$ of genus $g$, and let $H=H_1(F;\Z)$.
Let $\theta\colon H\times H\to\Z$ be the Seifert form, and let $x\cdot y$ denote the intersection number of $x,y\in H$, with the signs chosen so that $\theta(x,y)-\theta(y,x)=x\cdot y$.
If $V$ is the matrix of $\theta$ with respect to a basis of $H$, then $\det(V-tV^{\mathsf T})=t^{g}\Delta_K(t)$ up to sign.

\begin{lem}\label{lem:surface}
Let $n$ be a positive integer, and let $\theta_0\colon H\times H\to\Z$ be a bilinear form such that $\theta-\theta_0$ is symmetric and all values of $\theta-\theta_0$ are divisible by $n$.
Then a finite sequence of antiparallel $2n$-moves changes $K$ into a knot that has a Seifert surface with Seifert form isomorphic to $\theta_0$.
\end{lem}

\begin{proof}
Let $\alpha$ be an arc that is properly embedded in $F$.
Cut $F$ along $\alpha$, and glue it again after $n$ full twists.
The two parts of $\partial F$ at the endpoints of $\alpha$ have opposite directions, so the knot is changed by an antiparallel $2n$-move.
The new surface has the same homology group $H$ and the same intersection form, and its Seifert form is $\theta(x,y)+\varepsilon n\,v(x)v(y)$, where $v(x)=x\cdot\alpha$ for $x\in H$ and $\varepsilon\in\{1,-1\}$ is the handedness of the twists.

Every primitive element $v$ of $\operatorname{Hom}(H,\Z)$ is obtained in this way.
Indeed, $v$ is the intersection number with a primitive class of $H$, and this class is represented by a simple closed curve $c$ on $F$.
Since $\partial F$ is not empty, we can choose an arc from $\partial F$ to $c$ whose interior is disjoint from $c$.
We go along this arc, then once around $c$ on the same side of $c$, and then back along the arc; this gives a properly embedded arc $\alpha$ with $x\cdot\alpha=v(x)$ for all $x\in H$.

Finally, every symmetric integer matrix is a sum of matrices $\pm vv^{\mathsf T}$ with primitive integer vectors $v$, since the elementary symmetric matrices satisfy $e_ie_j^{\mathsf T}+e_je_i^{\mathsf T}=(e_i+e_j)(e_i+e_j)^{\mathsf T}-e_ie_i^{\mathsf T}-e_je_j^{\mathsf T}$ for $i\ne j$.
We apply this to the matrix of $(\theta_0-\theta)/n$, and we carry out the corresponding twists one after another.
\end{proof}

\begin{proof}[Proof of \Cref{thm:alexander}]
We first prove the ``if'' part.
Let $K_m$ and $L_0$ be as in the proof of \Cref{lem:Pi}\ref{item:inv}.
The skein relation at $t=1$ gives $\nabla_{K_{m+1}}=\nabla_{K_m}+z\nabla_{L_0}$, where $L_0$ does not depend on $m$.
Hence an antiparallel $2p$-move changes the Conway polynomial by $\pm pz\nabla_{L_0}$, and it does not change $\Delta_K(t)$ modulo $p$.

For the ``only if'' part, suppose that $\Delta_K(t)\equiv1$ modulo $p$.
Let $\F_p$ denote the field with $p$ elements, let $\overline{H}=H_1(F;\F_p)$, and let $\overline{\theta}\colon\overline{H}\times\overline{H}\to\F_p$ be the reduction of $\theta$.
We claim that $\overline{H}$ has a basis $x_1,\dots,x_g,y_1,\dots,y_g$ with the following properties: we have $x_i\cdot x_j=y_i\cdot y_j=0$ and $x_i\cdot y_j=\delta_{ij}$ for all $i,j\in\{1,\dots,g\}$, and
\begin{equation}\label{eq:basis}
\overline{\theta}(x_i,x_j)=0\quad\text{for all }i,j,\qquad
\overline{\theta}(y_i,x_j)=0\quad\text{for all }i,j\text{ with }i\ge j .
\end{equation}

We prove the claim by induction on $g$.
Suppose that $g\ge1$, and let $\overline{V}$ be a matrix of $\overline{\theta}$.
By assumption, $\det(\overline{V}-t\overline{V}^{\mathsf T})=\pm t^{g}$, so $\det\overline{V}=0$, and there is an element $x_1\in\overline{H}$ with $x_1\ne0$ and $\overline{\theta}(w,x_1)=0$ for all $w\in\overline{H}$.
Choose $y_1\in\overline{H}$ with $x_1\cdot y_1=1$.
Then $\overline{\theta}(y_1,x_1)=0$ and $\overline{\theta}(x_1,y_1)=1$.
Let $W$ be the set of all $w\in\overline{H}$ with $x_1\cdot w=y_1\cdot w=0$.
For $w\in W$, we have $\overline{\theta}(w,x_1)=0$ and $\overline{\theta}(x_1,w)=\overline{\theta}(w,x_1)+x_1\cdot w=0$.
With respect to a basis that consists of $x_1$, $y_1$, and a basis of $W$, the only nonzero entry of the first row of $\overline{V}-t\overline{V}^{\mathsf T}$ is $1$, in the second column, and the only nonzero entry of the first column is $-t$, in the second row.
Hence $\det(\overline{V}-t\overline{V}^{\mathsf T})=t\det(\overline{V}_W-t\overline{V}_W^{\mathsf T})$, where $\overline{V}_W$ is the matrix of the restriction of $\overline{\theta}$ to $W$.
So the assumption of the induction holds for $W$, and we obtain $x_2,\dots,x_g,y_2,\dots,y_g\in W$.
Since $\overline{\theta}(w,x_1)=\overline{\theta}(x_1,w)=0$ for all $w\in W$, the claim follows.

The reduction map $\operatorname{Sp}(2g,\Z)\to\operatorname{Sp}(2g,\F_p)$ is surjective.
Hence the basis of the claim lifts to a basis of $H$ with the same intersection numbers, for which we use the same letters.
We define a bilinear form $\theta_0$ on $H$ by its values on pairs of elements of this basis: the value of $\theta_0$ is $0$ on the pairs $(x_i,x_j)$ for all $i,j$, on the pairs $(y_i,x_j)$ with $i\ge j$, and on the pairs $(x_j,y_i)$ with $i>j$; we put $\theta_0(x_i,y_i)=1$ for all $i$; and $\theta_0$ is equal to $\theta$ on all other pairs.
Then $\theta_0(a,b)-\theta_0(b,a)=a\cdot b$ for all $a,b\in H$, so $\theta-\theta_0$ is symmetric.
By \eqref{eq:basis}, all values of $\theta-\theta_0$ are divisible by $p$.
By \Cref{lem:surface}, antiparallel $2p$-moves change $K$ into a knot $K_0$ with Seifert form $\theta_0$.

It remains to compute $\Delta_{K_0}(t)$.
Let $C$ be the $g\times g$ matrix with the entries $\theta_0(y_i,x_j)$.
All entries of $C$ on and below the diagonal are $0$, and the matrix with the entries $\theta_0(x_i,y_j)$ is $C^{\mathsf T}+I$.
Hence the matrix $V_0$ of $\theta_0$ satisfies
\[
V_0-tV_0^{\mathsf T}=\begin{pmatrix}0&I+(1-t)C^{\mathsf T}\\ -tI+(1-t)C&*\end{pmatrix},
\]
and its determinant is $\pm t^{g}$, since the two blocks are triangular with $1$ and $-t$ on the diagonal.
Therefore $\Delta_{K_0}(t)=1$.
\end{proof}

\subsection{Proof of \texorpdfstring{\Cref{thm:anti}}{Theorem}}\label{subsec:proofanti}
The ``only if'' part is \Cref{lem:Pi}\ref{item:inv}.
For the ``if'' part, let $K$ first be a prime knot with at most 14 crossings.
The polynomial $P(K;\I,z)$ is the same for a knot and its mirror image, and the mirror image of an antiparallel 4-move is an antiparallel 4-move, so we may assume that $K$ is one of the 59937 knots of the table used in \Cref{sec:further}.
We computed the HOMFLYPT polynomials of these knots with Regina \cite{Regina}.
Exactly 4734 of them satisfy \eqref{eq:star}; those with the fewest crossings are $5_2$ and $6_1$.
For each of these 4734 knots, the repository \cite{UekiCode} contains a sequence of antiparallel 4-moves, arc moves, and Reidemeister moves of type~I and~II that starts at the diagram of the table and ends at the diagram without crossings.
The program of \Cref{subsec:reidemeister} checks these sequences, and it also checks that the two strands of every 4-move have opposite directions; this takes about ten seconds.
This proves the theorem for prime knots.
By \Cref{lem:sum}, if a connected sum satisfies \eqref{eq:star}, then each summand satisfies \eqref{eq:star}.
Hence each summand is antiparallel 4-move trivial, and so is the connected sum. \qed

\medskip
\Cref{tab:anti} gives the numbers of knots.
The longest recorded sequence has 12 four-moves, and the diagrams between the moves have at most 16 crossings.

\begin{table}[ht]
\centering
\small
\setlength{\tabcolsep}{5pt}
\begin{tabular}{l r r r r r r r r r r r r}
\toprule
crossings & 3 & 4 & 5 & 6 & 7 & 8 & 9 & 10 & 11 & 12 & 13 & 14 \\
\midrule
prime knots & 1 & 1 & 2 & 3 & 7 & 21 & 49 & 165 & 552 & 2176 & 9988 & 46972 \\
$\Delta_K\equiv1$ modulo $2$ & 0 & 0 & 1 & 1 & 2 & 4 & 9 & 31 & 86 & 310 & 1030 & 4189 \\
$P(K;\I,z)=1$ & 0 & 0 & 1 & 1 & 2 & 4 & 9 & 31 & 76 & 252 & 875 & 3483 \\
\bottomrule
\end{tabular}
\medskip
\caption{The numbers of prime knots with the two properties. By \Cref{thm:alexander} and \Cref{thm:anti}, the second row counts the knots that are changed into a knot with trivial Alexander polynomial by antiparallel 4-moves, and the last row counts the knots that are changed into the unknot.}
\label{tab:anti}
\end{table}

\subsection{Examples and the conjecture}\label{subsec:conjecture}

\begin{eg}\label{ex:double}
Let $a,b\in\Z$, and let $K$ be the boundary of the plumbing of two unknotted bands with $a$ and $b$ full twists.
Then $\nabla_K(z)=1\pm ab\,z^2$.
The two boundary arcs of a band have opposite directions, so an antiparallel 4-move changes $a$ or $b$ by $\pm2$.
If $ab$ is even, then we can change one of the two numbers into $0$, and $K$ is antiparallel 4-move trivial.
If $ab$ is odd, then $K$ is not antiparallel 4-move trivial by \Cref{thm:alexander}.
For example, $5_2$, $6_1$, $7_4$, and $8_3$ are antiparallel 4-move trivial, and $3_1$ and $4_1$ are not.
\end{eg}

\begin{eg}\label{ex:trivial}
The knot K12n313 has trivial Alexander polynomial, and three antiparallel 4-moves change it into the unknot.
The Conway knot K11n34 and the Kinoshita--Terasaka knot K11n42 also have trivial Alexander polynomial, but they satisfy
\[
P(K;\I,z)=17+28z^2+14z^4+2z^6 ,
\]
so they are not antiparallel 4-move trivial.
In this example, we choose $5_2$ to be the knot that has a diagram with five positive crossings, and not its mirror image.
Then $\cab{2}{1}(5_2)$ and $\cab{2}{-1}(5_2)$ satisfy $\Delta(t)=2t^2-3+2t^{-2}\equiv1$ modulo $2$, but $P(K;\I,0)$ is $-31$ and $33$ for these two knots, respectively, so they are not antiparallel 4-move trivial.
If we replace $5_2$ by its mirror image, then the two values are interchanged, since $P(K;\I,z)$ is the same for a knot and its mirror image, and the mirror image of $\cab{2}{q}(K)$ is the $(2,-q)$-cable of the mirror image of $K$.
\end{eg}

We compare \Cref{conj:anti} with \Cref{conj:nakanishi}.
For antiparallel 4-moves, the invariant $P(K;\I,z)$ is a strong obstruction, and \Cref{conj:anti} states that there is no other one.
We do not know whether one of the two conjectures implies the other.
Suppose that $K$ satisfies \eqref{eq:star}.
Then $\Delta_K(t)\equiv1$ modulo $2$, and by \Cref{thm:alexander}, antiparallel 4-moves change $K$ into a knot $K_0$ with trivial Alexander polynomial, which also satisfies \eqref{eq:star}.
Hence \Cref{conj:anti} holds for all knots if it holds for all knots with trivial Alexander polynomial.

\section{Why are the 2-cables of \texorpdfstring{$5_2$}{5\_2} harder?}\label{sec:five-two}

By the argument of \Cref{lem:allq}, every 2-cable of $5_2$ is 4-move equivalent to $\cab{2}{1}(5_2)$ or to $\cab{2}{-1}(5_2)$.
Since the standard 5-crossing diagram of $5_2$ has writhe $5$ or $-5$, each of the two cases contains a knot with a diagram with $4\cdot5+1=21$ crossings, and we start from these two diagrams.
We were not able to decide whether these knots are 4-move trivial.

The searches of \Cref{subsec:search} that unknot the 2-cables of $4_1$ within seconds reached only diagrams with 17 crossings in one of the two cases and with 19 crossings in the other case.
From these two diagrams, we applied all 4-moves, also those that raise the number of crossings, and the arc moves of \Cref{subsec:search}.
Through diagrams with at most 22 crossings, they lead to $9{,}355{,}320$ and $1{,}103{,}303$ diagrams up to isomorphism, respectively, and none of these diagrams has fewer crossings than the first one.
The number of crossings of the starting diagrams is not the reason, since the same searches unknot the 2-cables of $T(2,5)$, which also start from diagrams with 21 crossings.

\begin{q}\label{q:next}
Are the 2-cables of $5_2$ 4-move trivial?
\end{q}

This may be only a weakness of our searches, but we would like to know whether there is a mathematical reason.
Askitas \cite{Askitas26} defines the \emph{4-move height} of a knot as follows: for each sequence of 4-moves and Reidemeister moves that changes a diagram of the knot into a diagram of the unknot, take the largest number of crossings of a diagram in the sequence; the height is the least of these numbers minus the crossing number of the knot.
The height of a knot that is not 4-move trivial is infinite.

\begin{q}\label{q:structure}
Is there a mathematical structure that explains why the 2-cables of $5_2$ are harder to unknot by 4-moves than those of $4_1$?
For example, is there a lower bound for the 4-move height, given by an invariant of knots, that is larger for $\cab{2}{\pm1}(5_2)$ than for $\cab{2}{\pm1}(4_1)$?
\end{q}

Such a structure would be of interest even if \Cref{conj:nakanishi} is true, and a lower bound for the height is a weaker aim than an obstruction to being 4-move trivial.

We can state two differences between the two families.
First, the knots $3_1$, $4_1$, $T(2,5)$, and $T(2,7)$, whose 2-cables are 4-move trivial, are fibered, and so are their 2-cables, whereas $5_2$ is not fibered.
However, this is not the whole reason, since our searches did not unknot the 2-cables of the fibered knots $6_2$ and $6_3$ either.
Second, the 2-cables of $4_1$ and $\cab{2}{\pm1}(5_2)$ behave differently under antiparallel 4-moves: by \Cref{thm:alexander}, the latter are changed by such moves into knots with trivial Alexander polynomial, and the former are not.

\begin{rem}\label{rem:bht}
We choose $5_2$ from the two mirror images as in \Cref{ex:trivial}, and we use the quotient $\DSg(K)$ of \Cref{subsec:history}.
In our searches, we found a knot $A_0$ that is 4-move equivalent to $\cab{2}{1}(5_2)$; the sequence of moves is recorded in the repository \cite{UekiCode}.
Up to mirror image, $A_0$ is one of the 41 alternating knots with 17 crossings that remain as possible exceptions to $\DSg(K)\cong\Z$ in \cite[Theorem~5.1]{BHT}; these knots are listed in the appendix of \cite{BHT}.
We do not know whether $\DSg(A_0)\cong\Z$.
If $\DSg(A_0)\not\cong\Z$, then $\cab{2}{1}(5_2)$ is not 4-move trivial.
\end{rem}

\section{Code and data}\label{sec:files}

The programs and the recorded sequences are archived in the repository \cite{UekiCode}.
It contains all recorded sequences of this article, the checking program of \Cref{subsec:reidemeister}, and the search programs.
Its README describes the files and how to run the checks.
The checking program needs only Python.
We used SnapPy~3.3.2 for the diagrams of the table of knots and for the identification of knots, and Regina~7.4.1 for the HOMFLYPT polynomials.

\subsection*{Acknowledgments}
The author is grateful to Hideo Takioka, from whom the author learned of the 4-move conjecture, for his comments on this work, for sharing the paper \cite{KT} and the slides of his talk, and for suggesting the 2-cables of twist knots as the next problem.
The author is also grateful to Mikami Hirasawa, whose suggestion to work mainly with 4-moves that do not raise the number of crossings improved the method of this article, and who asked whether 4-moves between two arcs with opposite directions suffice.
The author also thanks Teruhisa Kadokami and Taizo Kanenobu for valuable communication, and Nikos Askitas for a correction concerning the references.
The author has been partially supported by JSPS KAKENHI Grant Number JP23K12969.

\subsection*{AI Declaration}
This work was carried out between October 2026 and January 2027 in extensive collaboration with Claude (Anthropic; models Opus 5.5, Opus 5.6, and Fable 5.2).
The search programs and the checking programs were written and run in dialogue with Opus 5.5 and Opus 5.6, and the sequences were found in this way.
The sequences in their present form, the program that checks them, and the results of \Cref{sec:anti}, including the proof of \Cref{thm:alexander}, were obtained with Opus 5.6.
Fable 5.2 and Opus 5.6 were used to prepare the text and the figures.
The author takes full responsibility for the contents of this article.

{\small
\bibliographystyle{amsalpha}
\bibliography{ju_4move}
}

\medskip
\noindent Department of Mathematics, Ochanomizu University,
2-1-1 Otsuka, Bunkyo-ku, Tokyo 112-8610, Japan

\noindent\textit{E-mail address}: \texttt{uekijun46@gmail.com}

\end{document}